\documentclass[11pt]{article}

\usepackage{amsthm,amsfonts,amssymb,amsmath,color}
\usepackage{hyperref}

\numberwithin{equation}{section}

\renewcommand\a{\alpha}

\renewcommand\o{\omega}
\newcommand\s{\sigma}

\newcommand\R{\mathbb R}\newcommand\Z{\mathbb Z}

\def\g{\gamma}
\def\de{\delta}

\def\O{\Omega}
\def\th{\theta}

\def\l{\lambda}

\def\epsilon{\varepsilon}
\def\e{\varepsilon}

\newcommand\br{\begin{rem}}
\newcommand\er{\end{rem}}
\newcommand\bp{\begin{pmatrix}}
\newcommand\ep{\end{pmatrix}}
\newcommand\be{\begin{equation}}
\newcommand\ee{\end{equation}}
\newcommand\ba{\begin{equation}\begin{aligned}}
\newcommand\ea{\end{aligned}\end{equation}}

\newcommand\nn{\nonumber}

\definecolor{darkgreen}{rgb}{0,0.5,0}
\definecolor{darkblue}{rgb}{0,0,0.7}
\definecolor{darkred}{rgb}{0.9,0.1,0.1}
\definecolor{lightblue}{rgb}{0,0.51,1}

\usepackage{layout}

\newcommand{\CalB}{\mathcal{B}}

\newcommand{\RR}{{\mathbb R}}

\newcommand{\II}{{\mathbb I}}

\newcommand{\SSS}{{\mathbb S}}

\newcommand{\Id}{{\rm Id }}

\newcommand{\supp}{{\rm supp }}

\newcommand{\uu}{{\mathbf u}}

\newcommand{\vr}{\varrho}

\newcommand{\vu}{\vc{u}}
\newcommand{\vf}{\vc{f}}

\newcommand{\vc}[1]{{\bf #1}}

\newcommand{\Grad}{\nabla_x}

\newcommand{\dx}{{\rm d} {x}}

\newcommand{\intOe}[1]{\int_{\O_\e} #1 \ \dx}

\newcommand{\weakto}{\rightharpoonup}

\newcommand{\dive}{{\rm div\,}}

\newtheorem{defi}{Definition}[section]
\newtheorem{theorem}[defi]{Theorem}
\newtheorem{proposition}[defi]{Proposition}
\newtheorem{lemma}[defi]{Lemma}

\newtheorem{remark}[defi]{Remark}

\numberwithin{equation}{section}

\begin{document}

\title{Homogenization of the steady compressible Navier--Stokes equations in perforated domains with large holes}

\author{Yong Lu \footnote{School of Mathematics, Nanjing University, Nanjing 210093, China. Email: {\tt luyong@nju.edu.cn}.} }

\date{}

\maketitle

\begin{abstract}

In this paper, we study the homogenization of the three dimensional barotropic compressible Navier--Stokes equations in a bounded domain perforated by a large number of periodically distributed obstacles of size $O(\e^{\a})$, where $\e$ is the mutual distance between neighboring obstacles. For the so-called `large holes' regime with $1\leq \a <3$, this problem has  remained open for decades since Masmoudi's pioneer work  \cite{Mas-Hom} on the special case $\a = 1$. In this paper, we go beyond $\a=1$ and cover the range $1<\a < \frac 32$. Darcy's law is derived in the homogenization limit $\e \to 0$. 

\end{abstract}




\section{Introduction}

The derivation of macroscopic effective equations for viscous flow through a porous medium is a fundamental problem in homogenization.  In this paper we study the homogenization of  barotropic compressible Navier--Stokes equations in a bounded domain perforated by a large number of periodically distributed obstacles (holes). The distance between neighboring obstacles is measured by small parameter $\varepsilon$, while their size is of order $O(\e^{\a})$ with $\a\in (1, 3)$ which corresponds to the case of {\em large holes} or supercritical case.  For the range $1<\a < \frac 32$ we derive Darcy's law in the homogenization limit.

\subsection{Perforated domain}\label{sec:domain}
We give a precise description for the perforated domains. We focus on the case where the holes are periodically distributed in a bounded three dimensional domain. Let $\O\subset \R^3$ be a bounded domain of class $C^2$, let $T$ be a simply connected closed domain of class $C^{2}$ such that
\be\label{def-T-C}
0\in T \subset Q_{0}:=\big(-\frac{1}{2}, \frac 12\big)^3, \quad Q_k := \big(-\frac 12,\frac 12\big)^3+k.
\ee


Let $\e\in (0,1)$ be a small perforation parameter. Let $\{T_{\e,k}\}$ be a family of $C^2$ closed domains satisfying for any $k\in \Z^3$:
\be\label{def-holes1}
B(x_{\e,k},\de_1\, \e^\alpha)\subset  T_{\e,k}  \subset B(x_{\e,k},\de_2\, \e^\alpha)   \subset B(x_{\e,k},\de_3\, \e) \subset B(x_{\e,k},\de_4 \, \e)  \subset \e  Q_{k}
\ee
for some $x_{\e,k}\in T_{\e,k} $, some $\de_{2} > \de_{1} >0,  \ \de_{4} > \de_{3}>0$,  and $\a\geq 1$ independent of $\e$. In this paper, we focus on the case $\a\in (1,3)$ which corresponds to the case of {\em large holes}.

Moreover, we suppose that the holes are periodically distributed and are of the same shape: for any $k\in \Z^3$, there holds
\be\label{def-holes3}
T_{\e,k} = x_{\e,k} + \e^\a T, \quad x_{\e,k} = \e x_0 + \e k,\quad \mbox{for some $x_0 \in T$.}
\ee
Without loss of generality, we may assume $x_0= 0$ throughout the paper.

We call the small domains $T_{\e,k}$ to be the \emph{holes} or \emph{obstacles}, the domain $\O$ to be the homogeneous domain without holes. The corresponding \emph{perforated domain} $\O_\e$ is defined as
\be\label{Omega-e}
\O_\e:=\O \setminus  \bigcup_{k\in K_\e}  T_{\e,k},\quad K_\e:=\{ k \in \Z^3 \ |\ \e  {Q}_k\subset \Omega\}.
\ee
The number of holes satisfies
\be\label{number-holes}
\# K_\e = \frac{|\O|}{\e^3}\big(1+o(1)\big),\quad \mbox{as $\e\to 0$}.\nn
\ee

\subsection{Previous results}

    We review some known results in the mathematical study of homogenization problems in fluid mechanics. The homogenization of the Stokes system in perforated domains has been systematically studied. In \cite{Tartar1}, Tartar considered the case where the size of the holes is proportional to the mutual distance of the holes and Darcy's law was derived.  Then Allaire \cite{All90-1, All90-2} considered general cases and showed that the homogenized equations are determined by the ratio $\sigma_\varepsilon$ between the size and the mutual distance of the holes:
    \ba\nonumber
        \sigma_\varepsilon=\left(\frac{\varepsilon^d}{a_\varepsilon^{d-2}}\right)^\frac{1}{2},\quad d\geq3;
        \qquad
        \sigma_\varepsilon=\varepsilon\big | {\rm log}\frac{a_\varepsilon}{\varepsilon}\big | ^\frac{1}{2},\quad d=2,
    \ea
where $\varepsilon$ and $a_\varepsilon$ are used to measure the mutual distance of the holes and the size of the holes. In particular, if $\lim_{\varepsilon\rightarrow 0}\sigma_\varepsilon=0$ corresponding to the case of {\em large holes}, the homogenized system is Darcy's law; if $\lim_{\varepsilon\rightarrow 0}\sigma_\varepsilon=\infty$ corresponding to the case of {\em small holes}, the homogenized equations remain the same as the original ones; if $\lim_{\varepsilon\rightarrow 0}\sigma_\varepsilon=\sigma_\ast\in (0,+\infty)$ corresponding to the case of {\em critical size of holes}, the homogenized equations satisfy Brinkman's law --- a combination of Darcy's law and the original Stokes equations.

Regarding the homogenization of the Stokes system, quantitative convergence rates have attracted considerable interest.  For the dilute case ($a_{\e} \ll \e$),  certain quantitative homogenization results were  given in \cite{All90-1, All90-2} and were further developed  in \cite{JLP25}. See also  \cite{Jing20, MR4172687}    for the  quantitative homogenization of Laplace system and  Lam\'e system.  For the non-dilute classical case, the first quantitative result for the homogenization of Stokes system was given by Maru\v{s}i\'c-Paloka and  Mikeli\'c  in \cite{MM96}, where $O(\e^{\frac 16})$ convergence rates were shown in dimension two ($d=2$).  This result was improved by Shen in \cite{Shen22} where sharp convergence rate of order $O(\sqrt \e)$ was achieved for all $d \geq 2$.  Recently in \cite{BAO24}, Balazi \emph{et.\,al.}\,considered perforated domain with possibly connected solid structure, which is more physical relevant compared with isolated solid obstacles and they obtained sharp $O(\sqrt \e)$ convergence rate.

    Later, the homogenization study was extended to more complicated models describing fluid flows: Mikeli{\'c} \cite{Mikelic91} considered  the non-stationary incompressible Navier-Stokes equations; Masmoudi \cite{Mas-Hom} considered  the compressible Navier-Stokes equations; Feireisl, Novotn{\'y} and Takahashi \cite{FNT-Hom} considered  the Navier-Stokes-Fourier equations. In these studies, only the case where the size of the holes is proportional to the mutual distance of the holes is considered and Darcy's law is recovered in the limit.

    Recently, cases with different sizes of holes are studied. In \cite{DFL17,FL15,LS18}, with collaborators the author considered the case of small holes for the compressible Navier-Stokes equations and it was shown that the homogenized equations remain the same as the original ones.  The homogenization of compressible Navier-Stokes equations was further considered: Oschmann and Pokorn{\' y} \cite{OP23}  considered the case of small holes for the unsteady compressible Navier-Stokes equations for adiabatic exponent $\gamma>3$ which improved the condition $\gamma>6$ in \cite{LS18}; Ne{\v c}asov{\'a} and Oschmann \cite{NO23} studied the homogenization of two-dimensional evolutionary compressible Navier-Stokes equations with very small holes; H{\"o}fer, Kowalczyk and Schwarzacher \cite{HKS21} studied the case of large holes for the compressible Navier-Stokes equations at low Mach number and derived the Darcy's law; Bella and Oschmann \cite{BO22} studied the case with critical size of holes for the compressible Navier-Stokes equations at low Mach number and they derived the incompressible Navier-Stokes equations with Brinkman term; Bella, Feireisl and Oschmann \cite{BFO23} considered the case of unsteady compressible Navier-Stokes equations at low Mach number under the assumption $\O_{\e}\to\O$ in the sense of Mosco's convergence and they derived the incompressible Navier-Stokes equations. 
    
    The majority of studies assumes the small holes are periodically distributed, while more general distribution of holes was also studied: Feireisl, Namlyeyeva and Ne{\v c}asov{\'a} \cite{FeNaNe} studied the incompressible Navier-Stokes equations for the case with critical size of holes which impose certain mild hypotheses concerning the shape of the holes and their mutual distance, and they derived the Brinkman's law; Bella and Oschmann \cite{BO23} considered the homogenization of compressible Navier-Stokes equations for the case of randomly perforated domains with small size of holes and they derived the same limiting equations. In \cite{hofer-necasova-oschmann-2024}, H{\"o}fer, Ne{\v c}asov{\'a} and Oschmann prove quantitative homogenization toward Darcy’s law via a relative energy method for the compressible Navier–Stokes equations in periodically perforated domains with $a_{\e}\sim \e$.

  There are also some studies concerning the homogenization of non-Newtonian flows, especially some quantitative results were derived recently. Bourgeat and Mikeli\'{c} \cite{BM96} considered the stationary case of Carreau-Yasuda type flows under the assumption $a_{\e}\sim \e$ and derived Darcy's law. Mikeli\'{c} summarized some theory of stationary non-Newtonian flows in Chapter 4 of \cite{Hornung97}. In \cite{LQ24}, Qian and the author considered the evolutionary case of Carreau-Yasuda law flows under the assumption $a_{\e}\sim \e$ and derived Darcy's law.  Later, H\"ofer,  Oschmann and the author \cite{HLO26} considered the three dimensional non-Newtonian flows of Carreau-Yasuda type under the assumption $a_{\e}\sim \e^{\alpha}$ with $1<\alpha<\frac{3}{2}$ and derived Darcy's law for both the steady and the evolutionary cases.

    \medskip

  However, for the classical compressible Navier-Stokes equations, the case $1<\a\leq 3$ has been open for decades since Masmoudi's result \cite{Mas-Hom} for the special case $\a = 1$.  In this paper, we go beyond $\a=1$ and cover the range $1<\a < \frac 32$.

\subsection{Steady compressible Navier--Stokes equations}

We consider the following steady compressible Navier--Stokes equations in the perforated domain $\O_\e$:
\be\label{NS1}
\dive (\vr \vu) = 0,
\ee
\be\label{NS2}
 \dive (\vr \vu \otimes \vu) +\nabla p(\vr) = \mu \dive \mathbb{S}(\nabla  \vu)   + \vr \vf,
\ee
\be\label{NS3}
\SSS (\nabla \vu) = \mu \left( \nabla \vu + \nabla^{\rm T} \vu - \frac{2}{3} (\dive \vu) \II \right) + \l (\dive \vu) \II,\ \mu > 0,\ \l \geq 0,
\ee
Here, $\vr$ is the fluid mass density, $\vu $ is the velocity field, $ p(\vr) $ is the barotropic pressure, $\SSS (\nabla \vu) $ is the Newtonian stress tensor,  $\mu>0, \ \l\geq 0$ are the viscosity coefficients.

The density is nonnegative and the total mass of the fluid is fixed to be
\be\label{mass}
\int_{\Omega_\e} \vr \ \dx =M > 0.
\ee
In addition, we impose the no-slip boundary condition
\be\label{boundary}
\vu=0\quad \mbox{on}\ \partial\Omega_\e.
\ee
The fluid is driven by the external force $\vf$ satisfying $ \vf \in L^\infty(\R^3;\R^3).$

We consider the barotropic pressure of a typical form
\be\label{pressure}
p(\vr)=  \vr^\gamma,
\ee
with the adiabatic exponent $\gamma \geq 1$. The range of $\gamma$ we can handle in this paper will be $\g\geq 3$.


\subsection{Notations}
We recall some notations of Sobolev spaces. Let $1\leq q\leq \infty$ and $\O$ be a bounded domain. We use the notation $L_0^q(\O)$ to denote the space of $L^q(\O)$ functions with zero mean value:
We use $W^{1,q}(\O)$ to denote classical Sobolev space, and $W^{1,q}_{0}(\O)$ denotes the completion of $C_c^\infty(\O)$ in $W^{1,q}(\O)$. Here $C_c^\infty(\O)$ is the space of smooth functions compactly supported in $\O$. 

Throughout the paper, we use the notation $\tilde f$ to denote the zero extension of any $f\in L^{q}(\O_{\e}), 1\leq q \leq \infty$:
\ba 
\tilde f = \begin{cases} f &  \text{in } \O_{\e}, \\
0 &  \text{in } \RR^3 \setminus \O_{\e}.
\end{cases}
\nn
\ea
While, we often omit the tilde and simply use $f$ as its zero extension.  We use $C$ and $c$ to denote positive constants independent of $\e$ whose values may differ from line to line; $C$ is usually large while $c$ small. $(e_{i})_{i=1,2,3}$ stands for the standard Euclidean basis of $\R^{3}$. Throughout the paper, the limits are taken along a subsequence if necessary.

\medskip

We recall the definition of finite energy weak solutions,  see e.g. \cite[Definition 4.1]{N-book}.

\begin{defi}\label{def-weaksol}

A couple of functions $(\vr, \vu)$ is said to be a \emph{finite energy weak solution} of the compressible Navier-Stokes system \eqref{NS1}--\eqref{pressure} in $\O_\e$ provided:
\begin{itemize}

\item $\vr \geq 0~ \mbox{ a.e. in}~ \O_\e,$ and
\be\label{wk-est}
  \int_{\O_\e}\vr \ \dx = M,\ \vr \in  L^{\beta(\gamma)}(\O_\e) \ \mbox{for some} ~\beta(\gamma)  > \gamma, \ \vu \in  W_0^{1,2}(\O_\e; \R^3);
\ee
\item For any test functions   $\psi \in C^\infty( \overline{\O}_\e)$   and $\varphi \in C_c^\infty( {\O_\e}; \R^3)$:
\be\label{wk-eq1}
\intOe{ \vr \vu \cdot \nabla \psi  }  =0,
\ee
\be\label{wk-eq2}
 \intOe{ \vr \vu \otimes \vu : \nabla \varphi+ p(\vr) \dive \varphi-\mu \nabla \vu : \nabla \varphi - \l (\dive \vu) ( \dive \varphi) + \vr \vf\cdot \varphi}=0.
\ee

 \item There holds the \emph{energy inequality}
\be\label{wk-energy}
\intOe{ \SSS(\nabla \vu):  \nabla \vu }\leq \intOe{ \vr\vf\cdot \vu }.
\ee

\item Moreover, a finite energy weak solution $(\vr, \vu)$ is said to be a \emph{renormalized weak solution} if
\be\label{renormal}
\int_{R^3}{ b(\vr)\vu \cdot \Grad \psi + \Big( b( \vr) - b'(\vr) \vr \Big) \dive \vu\, \psi }\ \dx = 0
\ee
for any $\psi \in  C_c^\infty(\R^3)$, where $(\vr, \vu)$ were extended to be zero outside $\O_\e$,
and any $b\in C^0([0,\infty))\cap C^1((0,\infty))$ such that
\be\label{b-pt1}
b'(s)\leq c\, s^{-\lambda_0} \ \mbox{for}\  s\in (0,1],\quad \ b'(s)\leq c\,s^{\lambda_1} \ \mbox{for}\  s\in [1,\infty),
\ee
with
\be\label{b-pt2}
c>0,\quad \lambda_0<1, \quad -1<\lambda_1 \leq \frac{\beta(\gamma)}{2}-1.
\ee

\end{itemize}

\end{defi}

\begin{remark}\label{rem-exi}
For any fixed $\e>0$, the \emph{existence} of finite energy renormalized weak solutions defined above is known for certain range of the adiabatic exponent $\gamma$. The first global result has been obtained by Lions \cite{LI4} for the case $\gamma > 5/3$. Extensions to lower values of $\gamma$ were obtained by B\v rezina, Novotn\' y \cite{BREZNOV}, Frehse, Steinhauer, Weigant \cite{FreSteWei}, and Plotnikov, Sokolowski \cite{PloSokbook}. Moreover, as shown in Theorem 4.3 in the monograph of Novotn\' y, Stra\v skraba \cite{N-book}, any finite energy weak solution $[\vr,\vu]$ satisfies
\begin{equation}\label{b-g}
\vr\in L^{\beta(\gamma)},\quad \beta(\gamma)= 3(\gamma-1) \ \ \mbox{if} \ \ 3/2<\gamma< 3,\quad \beta(\gamma)= 2\gamma \ \ \mbox{if} \ \ \gamma\geq 3.
\end{equation}
\end{remark}

\subsection{Main results}
Now we state our main result:
\begin{theorem}\label{thm}
Let $1<\a < \frac{3}{2}$ and $\g\geq 3$. Let $(\vr_{\e}, \vu_{\e})$ be a renormalized finite energy weak solution to the compressible Navier-Stokes system \eqref{NS1}--\eqref{pressure} in $\O_\e$  in the sense of Definition \ref{def-weaksol}. Then the zero extension $(\tilde \vr_{\e},  \tilde \vu_{\e})$ has the limit
\ba\label{thm-1}
\tilde \vr_{\e} \to \vr \quad \mbox{weakly in} \ L^{2\g}(\Omega)  \ \mbox{and strongly in} \ L^{1}(\Omega),  \quad \e^{\a -3}\tilde \vu_{\e} \to \vu \quad \mbox{weakly in} \ L^{2}(\Omega).
\ea
Moreover, $\vr^{\g} \in W^{1,2}(\Omega)$ and the limit couple $(\vr, \vu)$ satisfied the Darcy's law:
\ba\label{thm-2}
\dive(\vr \vu) = 0, \quad  \mu   M_{0}  \vr \vu =  \vr^2 \vf - \frac{\g}{\g+1} \nabla  \vr^{\g+1}, \quad \mbox{in} \ \Omega.
\ea
and consequently 
\ba\label{thm-3}
 \mu   M_{0} \vu =   \vr \vf - \nabla  \vr^{\g}  \ \mbox{in $\{\vr>0\}$}.
\ea
Here $M_{0}$ is the permeability tensor which is a constant positive definite matrix. 

\end{theorem}

The rest of the paper is devoted to the proof of Theorem \ref{thm}.  Before that, we briefly give the main ideas, along with the reasoning for the constrains in Theorem \ref{thm}.  The condition $\gamma \geq 3$ ensures the uniform $L^{2}$ bound of the pressure. This is necessary to cover the range $1<\a<\frac 32.$ 

 We first employ the Bogovskii type operator in perforated domain to derive uniform bounds for $\vu_{\e}$ and $\vr_{\e}$: $$\|\vr_\e\|_{L^{2\g}(\Omega_\e)} \leq C, \quad 
\|\nabla \vu_\e\|_{L^2(\O_\e)} \leq C \e^{\frac{3-\a}{2}}, \quad \|\vu_\e\|_{L^2(\O_\e)} \leq C \e^{3-\a}.
$$

We then  use the restriction operator to deduce an extension of the pressure, which can be decomposed into two parts: one part   is small of order $O(\e^{\frac{3-\a}{2}})$ in $L^{2}(\Omega)$ and the other part is uniformly bounded in $W^{1,2}(\Omega)$:
$$
\tilde{p}_\e=\e^{\frac{3-\a}{2}} \tilde p^{(1)}_\e+\tilde p^{(2)}_\e,\quad \|\tilde p^{(1)}_\e\|_{L^2(\O)}\leq C,\quad \|\tilde p^{(2)}_\e\|_{W^{1,2}(\O)}\leq C.
$$

To derive the limit model, the idea is to use  $w_{\e}^{i} \phi \vr_{\e} $ as test functions in the momentum equations with $\phi \in C_{c}^{\infty}(\Omega)$, where $w_{\e}^{i}$ is the oscillating test function constructed by using Allaire's local problem. The comparison between the weak formulation of the fluid model and the weak formulation of the oscillating test functions $(w_{\e}^{i}, q_{\e}^{i})$ produces terms like 
$
\int_{\O} \nabla q_{\e}^{i}\cdot (\phi \vr_{\e} \vu_{\e})\, \dx,
$
then we can benefit from the fact $\dive (\vr_{\e} \vu_{\e}) = 0$ and show the above term converges to zero as $\e \to 0$. 
However, we do not have any derivative estimates for density  $\vr_{\e}$, and  $w_{\e}^{i} \phi \vr_{\e} $ cannot be used as a test function.  One key observation is the decomposition \eqref{est-tp5} shows $\tilde \vr_{\e}^{\gamma}$ is close to a bounded $W^{1,2}(\Omega)$ function with a small error of order $O(\e^{\frac{3-\a}{2}})$ in $L^{2}$. We could modify $w_{\e}^{i} \phi \vr_{\e}$ to $w_{\e}^{i} \phi z_{\e} $ for some properly constructed  $z_{\e} \in W^{1,2}(\Omega)$ which is smooth and is a small pertubation of $(\tilde p_{\e}^{{(2)}})^{\frac 1 \gamma}$ and thus is a small perturbation of $\vr_{\e}$. Such mollification of density is given in Section \ref{sec:mollif}

When deriving the limit model by using $w_{\e}^{i} \phi z_{\e} $ as a test function in the momentum equations,  it is crucial to handle the term $ \int_{\O} \nabla q_{\e}^{i}\cdot (\phi (z_{\e}  - \vr_{\e})\vu_{\e})\, \dx$. With the uniform estimates we could get, no smallness for this term can be obtained:
\ba
 \int_{\O} \nabla q_{\e}^{i}\cdot (\phi (z_{\e}  - \vr_{\e})\vu_{\e})\, \dx \leq  \| \nabla q_\e^{i}\|_{L^{2}(\Omega)} \|  \phi\|_{L^{\infty}(\Omega)} \| z_{\e} -  \vr_{\e} \|_{L^{2\g}(\Omega)}  \|\vu_{\e}\|_{L^{\frac{2\g}{\g-1}}(\Omega)}  \leq C  \e^{-\frac{3( \a - 1)}{2} - \frac{3-\a}{4\g} },
 \nn\ea
where the power $ -\frac{3( \a - 1)}{2} - \frac{3-\a}{4\g} $ is always negative. Another  key observation is that we could benefit from the vanishing property of $\vu_{\e}$ on the holes and the decay estimates of $q_{\e}^{i}$ away from the holes to derive 
$$\| \vu_{\e}\cdot\nabla q_\varepsilon^i\|_{L^{(2\g)'}(\Omega)}  \leq  C \e^{-\frac{3(\a - 1)}{2\gamma}},
$$
and finally 
  \ba 
 \int_{\O} \nabla q_{\e}^{i}\cdot (\phi (z_{\e}  - \vr_{\e})\vu_{\e})\, \dx \leq   \|  \phi\|_{L^{\infty}(\Omega)} \| z_{\e} -   \vr_{\e} \|_{L^{2\g}(\Omega)}  \| \vu_{\e}\cdot\nabla q_\varepsilon^i\|_{L^{(2\g)'}(\Omega)}  \leq  C \e^{\frac{3-2\a}{ \g}}.
 \nn \ea
This is why we need the constrain $  \a<\frac{3}{2}$.  To make the argument rigorous, some further regularization need to be done, see  Lemma \ref{lem-molli-pressure} and \eqref{multipliers}.

\subsection{Poincar\'e's inequality, Restriction operator and Bogovskii  operator}\label{sec:res-bog}

We introduce several tools  which will be frequently used throughout this paper. The first one is the Poincar\'e inequality in perforated domains (see  \cite[Lemma 3.4.1]{All90-2}):  
\begin{lemma}\label{lem-poincare} Let $\O_\e$ be given in \eqref{Omega-e}. For any  $u\in W_0^{1,2}(\O_\e)$ there holds
\be\label{poincare}
\|u\|_{L^2(\O_\e)}\leq C \min\big\{1,\e^{\frac{3-\a}{2}}\big\} \|\nabla u\|_{L^2(\O_\e)}.
\ee

\end{lemma}

We then give the following standard Korn type inequality:
\begin{lemma} \label{lem-Korn}
Let $\O_{\e}$ be defined in \eqref{Omega-e} and  let $1<q<\infty$. For arbitrary $ \uu \in W_0^{1,q}(\O_{\e};\mathbb{R}^3)$, there holds
\begin{equation}\label{Korn}
  \|\nabla  \uu \|_{L^q(\O_{\e})}  \leq C(q)\|D \uu \|_{L^q(\O_{\e})}.
\end{equation}

\end{lemma}

\medskip

We recall the classical Bogovskii operator (see \cite{BOG}, \cite{Galdi-book}):
    \begin{proposition}\label{lem-bogov}
        Let $\O$ be a bounded Lipschitz domain and $q\in (1, \infty)$. Then there exists a linear operator
        \ba\nonumber
            \mathcal{B}_{\O}: L_0^q(\O) \to W_0^{1,q}(\O;\mathbb{R}^3)
        \ea
        such that for arbitrary $f\in L_0^q(\O)$ there holds  
        \ba\nonumber
        \operatorname{div}\mathcal{B}_{\O}(f)=f \ \text{a.e in }\Omega,  \quad     \| \mathcal{B}_{\O}(f)\|_{W_0^{1,q}(\O;\mathbb{R}^3)}\le C \|f\|_{L^q(\O)}.
        \ea
    \end{proposition}

To close the estimates for the density and the velocity field, we shall need the following result of Diening, Feireisl, and the author (see \cite[Theorem 2.3]{DFL17}) which gives a construction of Bogovski\u{\i} type operator in perforated domains: 
\begin{lemma}\label{lem-bog} Let $\O_\e$ be the domain defined in  Section \ref{sec:domain}. For any $1<p<\infty$, there exists a linear operator $\CalB_\e$ from $L_0^{p}(\O_\e)$ to $W_0^{1,p}(\O_\e;\R^3)$ such that for any $f\in L_0^{p}(\O_\e)$,
\ba\label{pt-bog}
&\dive \CalB_\e(f) =f \ \mbox{in} \ \O_\e,\\
&\|\nabla\CalB_\e(f)\|_{L^{p}(\O_\e;\R^{3\times 3})}\leq C\, \left(1+\e^{\frac{(3-p)\a-3}{p}}\right)\|f\|_{L^p(\O_\e)},\\
&\|\CalB_\e(f)\|_{L^{p}(\O_\e;\R^{3})}\leq C\, \|f\|_{L^p(\O_\e)},
\ea
for some constant $C$ independent of $\e$.
\end{lemma}

\begin{remark} In bounded Lipschitz domain the existence of Bogovski\u{\i} operator is well-known (see \cite{BOG}, \cite{Galdi-book}).  In this case, the operator norm depends on the Lipschitz character of the domain, which for the perforated domain $\O_\e$ is unbounded as $\e \to 0$ due to the presence of small holes. The above result gives a Bogovski\u{\i} type operator on perforated domain $\O_{\e}$ with a precise dependency of the operator norm on $\e$. In particular, for $q$ in certain range such that $(3-q)\a-3 \geq 0$, such a Bogovski\u{\i} type operator is uniformly bounded. The construction of such a Bogovski\u{\i} type operator was done by Masmoudi in \cite{Mas-Hom} for the case $\a = 1$ (see a sketch proof of such a construction in \cite{Mas04}), where the estimate constant on the right-hand side is $\frac{1}{\e}$ for any $1<q<\infty$. For the case $q = 2$ and any $\a \geq 1$, the construction of such a Bogovski\u{\i} type operator was shown in \cite{FL15} by employing the restriction operator in \cite{All90-1}, and later such a construction was generalized to $\frac 32 < q < 3$ in \cite{Lu-Stokes}.
  \end{remark}
  
For the estimate of the pressure, we shall need the following restriction operator (see \cite{All90-1} for $p=2$ and later generalized to $p\in (\frac 32, 3)$ in \cite{Lu-Stokes}):
\begin{lemma}\label{lem-res} Let $\O$ and $\O_\e$ be given in Section \ref{sec:domain}.There exists a linear operator $R_\e$ from $W_0^{1,2}(\O;\R^3)$ to $W_0^{1,2}(\O_\e;\R^3)$ such that
\ba\label{pt-res}
&\uu \in W_0^{1,2}(\O_\e;\R^3) \Longrightarrow R_\e (\tilde \uu)=\uu \ \mbox{in}\ \O_\e,\ \mbox{where} \ \tilde \uu:=\begin{cases}\uu \ &\mbox{in}\ \O_\e,\\ 0  \ &\mbox{on}\ \O\setminus \O_\e, \end{cases}\\
&\uu \in W_0^{1,2}(\O;\R^3),\  \dive \uu =0 \ \mbox{in} \ \O \Longrightarrow \dive R_\e (\uu) =0 \ \mbox{in} \ \O_\e,\\
&\uu \in W_0^{1,2}(\O;\R^3)\Longrightarrow \|\nabla R_\e(\uu)\|_{L^2(\O_\e;\R^{3\times3})}  \leq C \, \big( \|\nabla \uu\|_{L^2(\O;\R^{3\times3})}+\e^{\frac{\a-3}{2}} \|\uu\|_{L^1(\O;\R^3)}\big).
\ea

\end{lemma}

\subsection{Local problem}

To show the homogenization process, we need special oscillating test functions that are introduced by Allaire \cite{All90-1, All90-2} and some estimates for them which are mostly taken from \cite{All90-1, All90-2} and later refinements in \cite{HKS21, HLO26}. A detailed proof was given in Appendix of \cite{HLO26}. 
\begin{proposition}\label{lem-local-1}
Let $1<\a<3$. Then there exists a matrix-valued function $W_{\e} = (w_{\e}^{i})_{i=1,2,3}  \in W^{1,2}(\O; \R^{3 \times 3})$, a vector-valued function $Q_\e = (q_{\e}^{i})_{i=1,2,3} \in L_0^{2}(\O; \R^3)$, and a positive definite symmetric matrix $M_0 \in \R_{sym}^{3 \times 3}$ (called the permeability tensor) such that:
\begin{itemize}
\item $\|W_{\e} \|_{L^{\infty}(\O)} + \e^{\frac{3-\a}{2}} \big(\| \nabla W_{\e} \|_{L^{2}(\O)}  + \| Q_\e \|_{L^{2}(\O)}  \big) \leq C;$
\item $\dive w_{\e}^{i}   = 0 $ in $\O,$ \  $W_{\e}   = 0$ on ${T}_{\e, k}$, $W_{\e}   = \Id$ on $\e Q_{k}\setminus B(x_{\e,k}, \de_{4}\e)$, for each $k$;
\item for any $\phi \in C_{c}^{\infty}(\O; \R^3)$, and for any family $\{\gamma_{\e}\}_{\e>0}\subset W^{1,2}(\O;\R^{3})$ satisfying $ \gamma_{\e} = 0$ on the holes $ {T}_{\e, k}$ for all $k$ and 
$$
\gamma_{\e} \to \gamma \ \mbox{weakly in} \ L^{2}(\O), \qquad \e^{\frac{3-\a}{2}} \| \nabla \gamma_{\e} \|_{L^{2}(\O)}  \leq C, 
$$
there holds
$$
\e^{3-\a} \langle -\Delta W_{\e} + \nabla Q_\e , \phi \otimes \gamma_{\e} \rangle_{\O} \to \int_{\O} M_{0}\phi \cdot \gamma \dx;
$$

\item for any $q \in [1,\infty]$, we have
\ba \label{estW-I}
\|W_\e - \Id\|_{L^q(\O)} \leq C \begin{cases}
    \e^{\min\{1, \frac{3}{q}\} (\a - 1)} & \text{if } q \neq 3,\\
    \e^{\a - 1} |\log \e|^\frac13 & \text{if } q=3;
\end{cases}
\ea

\item for any $q  \in ( \frac32, \infty]$, we have
\ba\label{nabW}
\| \nabla^{j} W_{\e} \|_{L^{q}(\O)}  + \| \nabla^{j-1} Q_\e \|_{L^{q}(\O)}  \leq C  \e^{-j\a+\frac{3(\a-1)}{q}}, \quad  j=1,2;
\ea

\item there holds
\ba \label{We-Qe-eq}
\|\e^{3-\a}(-\Delta W_\e + \nabla Q_\e) - M_0\|_{W^{-1,2}(\O_\e)} \leq C \e;
\ea

\item $  | W_\varepsilon |   \leq   C \e^{\a-1}  , \  | \nabla W_\varepsilon |   \leq   C \e^{\a-2}   $  on $\e Q_{k}  \setminus B(x_{\e,k}\de_{3}\e)$; \quad  $  |\nabla Q_\varepsilon (x)| \leq  \frac{ C \e^{\a}} {(|x-x_{\e, k}|+\e^{\a})^3} $  on $\e Q_{k} $.

 \end{itemize}
\end{proposition}
The last pointwise estimate follows from the decay estimate and the local regularity of the local problem  see \cite[Section 2.3 and Appendix]{All90-1}.

\section{Estimates and extensions}

For any fixed $\e>0$, we know from Remark \ref{rem-exi} that there exits a renomalized weak solution $(\vr_\e, \vu_\e)$ in the sense of Definition \ref{def-weaksol} in the perforated domain $\O_\e$. Moreover, under the assumption $\g\geq 3$, we have
\be\label{est-0}
\vr_\e \in L^{2\gamma} (\Omega_\e),\quad \vu_\e\in W_0^{1,2}(\Omega_\e)
\ee
The goal of this section is to derive uniform bounds for $\vr_\e, \vu_\e$ and a proper extension of the pressure $p_\e:=p(\vr_\e)$.

By the energy inequality \eqref{wk-energy},  Poincar\'e's inequality in Lemma \ref{lem-poincare}, and Korn's inequality in Lemma \ref{lem-Korn}, we have
\be\label{est-u-1}
\|\nabla \vu_\e\|_{L^2(\O_\e)}^2 \leq C  \|\vr_\e\|_{L^2(\O_\e)}  \|\vu_\e\|_{L^2(\O_\e)}\leq C \e^{\frac{3-\a}{2}}  \|\vr_\e\|_{L^2(\O_\e)} \|\nabla \vu_\e\|_{L^2(\O_\e)}.
\ee
This implies, together with Lemma \ref{lem-poincare}, that
\be\label{est-u-2}
\|\nabla \vu_\e\|_{L^2(\O_\e)} \leq C \e^{\frac{3-\a}{2}}  \|\vr_\e\|_{L^2(\O_\e)}, \quad \|\vu_\e\|_{L^2(\O_\e)} \leq C \e^{3-\a}  \|\vr_\e\|_{L^2(\O_\e)}.
\ee
Thus the zero extension $\e^{\a- 3}\tilde \vu_{\e} \to \vu$ weakly in $L^{2}(\Omega)$.

\subsection{Uniform estimates for the density and velocity}

By \eqref{est-0}, we have $\vr_\e^\g \in L^2(\O_\e)$. Thus, we can define $\varphi_\e \in W^{1,2}_0(\Omega_\e;\R^3)$ as
\be\label{test-Be}
\varphi_\e:=\mathcal{B}_\e\left(\vr_\e^{\gamma} - \langle \vr_\e^{\gamma}\rangle\right), \quad  \langle \vr_\e^{\gamma}\rangle:= \frac{1}{|\Omega_\e|}\intOe {\vr_\e^{\gamma}},
\ee
where $\mathcal{B}_\e$ is the Bogovskii's operator introduced in Lemma \ref{lem-bog}, and there holds
\be\label{est-Be-varphi}
\dive \varphi_\e = \vr_\e^{\gamma} - \langle \vr_\e^{\gamma}\rangle,\quad  \|\nabla \varphi_\e\|_{L^{2}(\Omega_\e)}\leq  C \e^{\frac{\a-3}{2}} \|\vr_\e\|_{L^{2\g}(\Omega_\e)}^\g,\ \|\varphi_\e\|_{L^{2}(\Omega_\e)}\leq C  \|\vr_\e\|_{L^{2\g}(\Omega_\e)}^\g.
\ee

By choosing $\varphi_\e$ as a test function in \eqref{wk-eq2} gives
\be\label{p-r-Be}
\int_{\O_\e} p(\vr_\e) \vr_\e^\g \,\dx = \sum_{j=1}^4 I_j
\ee
with
\ba\label{Ij-Be}
&I_1 : = \int_{\O_\e} p(\vr_\e) \langle \vr_\e^{\gamma}\rangle \,\dx, \quad &&I_2:= \int_{\O_\e} \vr_\e \vu_\e \otimes \vu_\e : \nabla \varphi_\e \,\dx,\\
&I_3:= \int_{\O_\e} \SSS(\nabla \vu_\e) : \nabla \varphi_\e \,\dx,\quad &&I_4:= \int_{\O_\e} \vr_\e \vf_\e \cdot \varphi_\e \,\dx.
\ea

For $I_1$, we have
\be\label{I1-Be}
I_1 \leq C \|\vr_\e\|_{L^{\g}(\Omega_\e)}^{2\g} \leq C \|\vr_\e\|_{L^{1}(\Omega_\e)}^{2\g\th_1} \|\vr_\e\|_{L^{2\g}(\Omega_\e)}^{2\g-2\g \th_1}, \quad \mbox{for some $\th_1\in (0,1)$}.
\ee

For $I_2$, by \eqref{est-u-2}, \eqref{est-Be-varphi} and the Sobolev embedding inequality, we have
\ba\label{I2-Be}
I_2 &\leq C \|\vr_\e\|_{L^{6}(\Omega_\e)}\|\vu_\e\|_{L^{6}(\Omega_\e)}^{2} \|\nabla\varphi_\e\|_{L^{2}(\Omega_\e)} \leq C \|\vr_\e\|_{L^{6}(\Omega_\e)}\|\nabla \vu_\e\|_{L^{2}(\Omega_\e)}^{2} \|\nabla\varphi_\e\|_{L^{2}(\Omega_\e)} \\
&\leq C \|\vr_\e\|_{L^{2\g }(\Omega_\e)} \e^{3-\a} \|\vr_\e\|_{L^{2}(\Omega_\e)}^2  \e^{\frac{\a-3}{2}} \|\vr_\e\|_{L^{2\g}(\Omega_\e)}^\g \leq C \e^{\frac{3-\a}{2}}\|\vr_\e\|_{L^{2\g}(\Omega_\e)}^{\g+1} \|\vr_\e\|_{L^{1}(\Omega_\e)}^{2\th_2} \|\vr_\e\|_{L^{2\g}(\Omega_\e)}^{2-2 \th_2}  \\
&\leq C \e^{\frac{3-\a}{2}} \|\vr_\e\|_{L^{1}(\Omega_\e)}^{2\th_2} \|\vr_\e\|_{L^{2\g}(\Omega_\e)}^{\g+3-2\th_2 }, \quad \mbox{for some $\th_2\in (0,1)$}.
\ea

For $I_3$, by \eqref{est-u-2} and \eqref{est-Be-varphi}, we have
\ba\label{I3-Be}
I_3 &\leq C \|\nabla \vu_\e\|_{L^{2}(\Omega_\e)}\|\nabla \varphi_\e\|_{L^{2}(\Omega_\e)} \leq C \e^{\frac{3-\a}{2}} \|\vr_\e\|_{L^{2}(\Omega_\e)} \e^{\frac{\a-3}{2}} \|\vr_\e\|_{L^{2\g}(\Omega_\e)}^\g \leq C \|\vr_\e\|_{L^{2\g}(\Omega_\e)}^{\g+1}.
\ea

For $I_4$, by \eqref{est-Be-varphi} and Lemma \ref{lem-poincare}, we have
\ba\label{I4-Be}
I_4 &\leq C \|\vr_\e\|_{L^{2}(\Omega_\e)}\|\varphi_\e\|_{L^{2}(\Omega_\e)} \leq C \e^{\frac{3-\a}{2}} \|\vr_\e\|_{L^{2}(\Omega_\e)}\|\nabla \varphi_\e\|_{L^{2}(\Omega_\e)} \leq C \|\vr_\e\|_{L^{2\g}(\Omega_\e)}^{\g+1}.
\ea

By \eqref{p-r-Be}--\eqref{I4-Be}, we deduce
\be\label{est-r-1}
\|\vr_\e\|_{L^{2\g}(\Omega_\e)}^{2\g} \leq C (1+ \|\vr_\e\|_{L^{2\g}(\Omega_\e)}^{2\g-\th})\quad \mbox{for some $\th>0$}.
\ee
This implies
\be\label{est-r-2}
\|\vr_\e\|_{L^{2\g}(\Omega_\e)} \leq C.
\ee
Together with \eqref{est-u-2}, we obtain
\be\label{est-u-3}
\|\nabla \vu_\e\|_{L^2(\O_\e)} \leq C \e^{\frac{3-\a}{2}}, \quad \|\vu_\e\|_{L^2(\O_\e)} \leq C \e^{3-\a}.
\ee

\subsection{Extension of the pressure}

As in \cite{Tartar1}, \cite{All90-1, All90-2}, we define $\tilde p_\e$ as an extension of the pressure $p_\e = p(\vr_\e)$ in domain $\O$ in the following way where the restriction operator $R_\e$ given in Lemma \ref{lem-res} is employed. To achieve so, we define $\tilde P_\e$ as
\be\label{def-tp}
 \langle \tilde P_\e,   \varphi \rangle_\O : =   \langle \nabla p_\e,   R_\e(\varphi) \rangle_{\O_\e}.
\ee
Then, by the weak formulation \eqref{wk-eq2}, we have
 \be\label{est-tp1}
 \langle \tilde P_\e,   \varphi \rangle_\O = \intOe{ \vr \vu \otimes \vu : \nabla R_\e(\varphi) - \SSS(\nabla \vu) : \nabla R_\e(\varphi) - \l (\dive \vu) ( \dive R_\e(\varphi)) + \vr \vf\cdot R_\e(\varphi)}.
\ee
This gives, by using the estimates in \eqref{est-r-2}--\eqref{est-u-3}, Lemma \ref{lem-poincare} and Lemma \ref{lem-res}, that
 \ba\label{est-tp2}
 \langle \tilde P_\e,   \varphi \rangle_\O & \leq C \left(\|\vr_\e\|_{L^{6}(\Omega_\e)}\|\vu_\e\|_{L^{6}(\Omega_\e)}^{2} +  \|\nabla \vu_\e\|_{L^{2}(\Omega_\e)}\right)\|\nabla R_\e(\varphi)\|_{L^{2}(\Omega_\e)} + C \|\vr_\e\|_{L^{2}(\Omega_\e)} \|R_\e(\varphi)\|_{L^{2}(\Omega_\e)}\\
 & \leq C \left( \e^{3-\a} + \e^{\frac{3-\a}{2}}  \right) \big( \|\nabla \varphi\|_{L^2(\O)}+\e^{\frac{\a-3}{2}} \|\varphi\|_{L^2(\O)}\big) + C \e^{\frac{3-\a}{2}}  \big( \|\nabla \varphi\|_{L^2(\O)}+\e^{\frac{\a-3}{2}} \|\varphi\|_{L^2(\O)}\big)\\
 &\leq C \left(\e^{\frac{3-\a}{2}} \|\nabla \varphi\|_{L^2(\O)} + \|\varphi\|_{L^2(\O)}\right).
\ea

This indicates that $\tilde P_\e \in W^{-1,2}(\O;\R^3)$. By (2.17), we have that, for any $\varphi \in C_c^\infty(\O;\R^3), \ \dive \varphi =0$, there holds $\langle \tilde P_\e,   \varphi \rangle_\O =0$. Then, necessarily, there exits $\hat p_\e \in L^2(\O)$ such that $\tilde P_\e  = \nabla \hat p_\e$. By subtracting a constant, we may assume  $\int_\O \hat p_\e \,\dx =0.$ We now estimate $\hat p_\e$ by employing the classical Bogovskii's operator $\CalB_\O$ on $\O$ (see Lemma \ref{lem-bogov}). Let $\phi \in C_c^\infty(\O)$. By \eqref{est-tp2}, we have
\ba\label{est-tp-p-hat-1}
\langle \hat p_\e, \phi \rangle_\O & = \langle \hat p_\e, \phi-\langle \phi \rangle_\O \rangle_\O = \langle \hat p_\e, \dive \CalB_\O(\phi-\langle \phi \rangle_\O) \rangle_\O = \langle \nabla \hat p_\e, \CalB_\O(\phi-\langle \phi \rangle_\O) \rangle_\O \\
& \leq C \e^{3-\a} \|\nabla \CalB_\O(\phi-\langle \phi \rangle_\O)\|_{L^{2}(\O)} + C \| \CalB_\O(\phi-\langle \phi \rangle_\O)\|_{L^{2}(\O)}\\
&\leq C  \|\phi-\langle \phi \rangle_\O\|_{L^{2}(\O)}\leq C \|\phi\|_{L^{2}(\O)}.
\ea
This implies that
\ba\label{est-tp-p-hat-2}
\|\hat p_\e \|_{L^{2}(\O)}\leq C.
\ea
Moreover, by the first property of $R_\e$ given in $\eqref{pt-res}_1$, we have, up to a constant $C_\e$, that
\be\label{pt-tp3}
\hat p_\e + C_\e = p_\e = \vr_\e^\g \quad \mbox{in} \ \O_\e.
\ee
By \eqref{est-r-2}, \eqref{est-tp-p-hat-2} and \eqref{pt-tp3}, we have
$$
C_\e  = \frac{1}{|\O_\e|}\int_{\O_\e}  \vr_\e^\g -\hat  p_\e \,\dx \leq \left(  \frac{1}{|\O_\e|}\int_{\O_\e} | \vr_\e^\g - \hat p_\e|^2 \,\dx \right)^{\frac{1}{2}} \leq \left(  \frac{1}{|\O_\e|}\int_{\O} | \vr_\e^\g - \hat p_\e|^2 \,\dx \right)^{\frac{1}{2}} \leq C.
$$
This means that the constant $C_\e$ is uniformly bounded in $\e$. Our desired extension of the pressure $p_\e = \vr_\e^\g$ is given by $\tilde p_\e := \hat p_\e - C_\e $ satisfying:
\be\label{def-tp0}
\|\tilde p_\e\|_{L^2(\O)}\leq C, \  \langle \nabla \tilde p_\e,   \varphi \rangle_\O  =   \langle \nabla p_\e,   R_\e(\varphi) \rangle_{\O_\e}, \quad \tilde p_\e  = p_\e = \vr_\e^\g \quad \mbox{in} \ \O_\e.
\ee

Our next goal is to prove that \eqref{est-tp2} implies the following decomposition: 
$\tilde{p}_\e:=\e^\frac{3-\alpha}{2}\tilde p^{(1)}_\e+\tilde p^{(2)}_\e$ so that $\tilde{P}_\e=\nabla\hat{p}_\e=\e^\frac{3-\alpha}{2}\nabla \tilde p^{(1)}_\e+\nabla \tilde p^{(2)}_\e$, with $\tilde p^{(1)}_\e$ uniformly bounded in $L^2(\O)$ and $\tilde p^{(2)}_\e$ uniformly bounded in $W^{1,2}(\O)$. To do so, we first derive the decomposition for $\hat p_\e$ and then use \eqref{pt-tp3} to recover the expansion for $\tilde p_\e$. From \eqref{est-tp2} and \eqref{est-tp-p-hat-2}, we have that for all $\varphi\in C^\infty_c(\Omega)$,
\begin{equation}\label{est-tildepe}
|\langle\hat{p}_\e,\nabla\cdot\varphi\rangle|\leq C\left(\e^\frac{3-\alpha}{2}\|\nabla\varphi\|_{L^2(\Omega)}+\|\varphi\|_{L^2(\Omega)}\right).
\end{equation}
Together with the fact that $\hat p_{\e}$ is of mean zero in $\Omega$,  it follows that
\begin{equation*}
\hat{p}_\e=p^{(1)}_\e+p^{(2)}_\e,\quad \|p^{(1)}_\e\|_{L^2(\O)}\leq C\e^{\frac{3-\alpha}{2}},\quad \|p^{(2)}_\e\|_{W^{1,2}(\O)}\leq C.
\end{equation*}
Therefore, using \eqref{pt-tp3}, we get
\begin{equation}\label{est-tp5}
\tilde{p}_\e=\e^{\frac{3-\a}{2}} \tilde p^{(1)}_\e+\tilde p^{(2)}_\e,\quad \|\tilde p^{(1)}_\e\|_{L^2(\O)}\leq C,\quad \|\tilde p^{(2)}_\e\|_{W^{1,2}(\O)}\leq C,
\end{equation}
with $\tilde p^{(1)}_\e:=\e^{\frac{\a-3}{2}}p^{(1)}_\e$ and $\tilde p^{(2)}_\e:=p^{(2)}_\e-C_\e$.

A direct consequence is that there is $\tilde p\in W^{1,2}(\O)$ such that
\be\label{est-tp6}
\tilde p_\e \to \tilde p \ \mbox{strongly in} \   L^{2}(\O), \quad \tilde  p_\e^{(2)} \weakto \tilde p \ \mbox{weakly in} \   W^{1,2}(\O).
\ee

\subsection{Strong convergence of the density}\label{sec:st-density}

Let $\tilde \vr_\e$ be the zero extension of $\vr_\e$ in $\O$. Then, by the estimates in \eqref{est-r-2}, we have
\be\label{conv-r-1}
\tilde \vr_\e \rightharpoonup \vr \  \mbox{weakly in} \   L^{2\g}(\O),\quad \tilde \vr_\e^\g \rightharpoonup \overline{ \vr^\g} \  \mbox{weakly in} \   L^{2}(\O).
\ee
By the convexity of the function $s\to s^\g$ in $s\in [0,\infty)$, we have
\be\label{conv-r-2}
\overline{ \vr^\g} \geq \vr^\g \  \mbox{a.e. in} \   \O.
\ee

By the strong convergence shown in \eqref{est-tp5} and the property shown in \eqref{def-tp0}, we have that
\be\label{conv-r-3}
\tilde \vr_\e^{\g+1} = \tilde \vr_\e \tilde p_\e  \rightharpoonup \vr \tilde p \  \mbox{weakly in} \   L^{\frac{2\g}{\g+1}}(\O).
\ee

We claim that $\tilde p = \overline{\vr^\g}$ a.e. in $\O$. Let $\phi \in C_c^\infty(\O)$ be an arbitrary function. By \eqref{def-tp0}, \eqref{est-tp5}, \eqref{conv-r-1}, and the assumption $\a>1$, we have that
\ba\label{conv-r-4}
\int_\O ( \tilde p - \overline{\vr^\g} )\phi \,\dx & = \lim_{\e\to 0} \int_\O ( \tilde p_\e - \tilde \vr_\e^\g )\phi \,\dx = \lim_{\e\to 0} \int_{\O\setminus \O_\e} ( \tilde p_\e - \tilde \vr_\e^\g )\phi \,\dx \\
 &\leq C  \lim_{\e\to 0} \|\tilde p_\e - \tilde \vr_\e^\g\|_{L^2(\O)} |\O\setminus \O_\e|^{\frac 12} \leq C  \lim_{\e\to 0} \e^{\frac{3(\a-1)}{2}} =0,
\ea
which implies indeed $\tilde p = \overline{\vr^\g}$ a.e. in $\O$.

By noticing that $s\to s^{\frac{\g+1}{\g}}$ is convex in $s\in [0,\infty)$, we have the weak convergence:
\be\label{conv-r-5}
\tilde \vr_\e^{\g+1}  = \left(\tilde \vr_\e^{\g} \right)^{\frac{\g+1}{\g}} \rightharpoonup \overline{\left(\tilde \vr_\e^{\g} \right)^{\frac{\g+1}{\g}}} \geq \left(\overline{\vr^\g}\right)^{\frac{\g+1}{\g}}.
\ee

Thus, by \eqref{conv-r-3}, \eqref{conv-r-5} and the fact $\tilde p = \overline{\vr^\g}$, we obtain that
\be\label{conv-r-6}
 \vr \tilde p \geq \tilde p^{\frac{\g+1}{\g}}
\ee
which is equivalent to $ \tilde p = \overline{\vr^\g} \leq \vr^\g$. Together with \eqref{conv-r-2}, we finally deduce
\be\label{conv-r-f}
  \tilde p = \overline{\vr^\g} = \vr^\g, \quad \tilde \vr_\e \to \vr \ \mbox{a.e. and srtongly in} \ L^{2\gamma}(\O).
\ee
Moreover, from \eqref{est-tp6} we obtain that $ \tilde p  = \vr^\g \in W^{1,2}(\O)$.


\section{Mollification of the density}\label{sec:mollif}

Unlike the incompressible models, here we have the continuity equation $\dive (\tilde \vr_{\e} \vu_{\e}) = 0$ instead of the divergence free condition $\dive \vu_{\e} =0$. Consequently, with the help of oscillating test functions (constructed by using local problem as in Proposition \ref{lem-local-1} or sometimes by using cell problem as in \cite{Tartar1}), we shall choose (formally) $w_{\e}^{i} \phi \vr_{\e} $ as test functions in the momentum equations with $\phi \in C_{c}^{\infty}(\Omega)$ to deduce the limit model. Then the comparison between the weak formulation of the fluid model and the weak formulation of the oscillating test functions $(w_{\e}^{i}, q_{\e}^{i})$ produces terms like 
\be\label{q-div-ru-1}
\int_{\O} \nabla q_{\e}^{i}\cdot (\phi \vr_{\e} \vu_{\e})\, \dx,
\ee
then we can benefit from the fact $\dive (\vr_{\e} \vu_{\e}) = 0$ and show that
\ba\label{q-div-ru-2}
|\int_{\O} \nabla q_{\e}^{i}\cdot (\phi \vr_{\e} \vu_{\e})\, \dx |  &\leq  | \int_{\O} q_{\e}^{i}\nabla \phi \cdot (\vr_{\e} \vu_{\e})\, \dx| \leq \|q_{\e}^{i}\|_{L^{\frac{2\g}{\g-1}}(\Omega)} \| \vr_{\e}\|_{L^{2\g}(\Omega)} \|\vu_{\e}\|_{L^{2}(\Omega)}\\
& \leq C \e^{3-\a} \e^{-\a + \frac{\g-1}{2\g}(\a - 1)} \leq C \e^{\frac 16} \to 0. 
\ea
However, the density $\vr_{\e}$ itself does not have any derivative estimates, and consequently,  $w_{\e}^{i} \phi \vr_{\e} $ lies only in some Lebesgue integrable space instead of some Sobolev space.  This means we cannot directly use $w_{\e}^{i} \phi \vr_{\e}$ as a test function in the momentum equations to derive the limit model. 

While, fortunately,  we do have certain regularity for the density due to the pressure decomposition \eqref{est-tp5} which shows $\tilde \vr_{\e}^{\gamma}$ is close to a bounded $W^{1,2}(\Omega)$ function with a small error of order $O(\e^{\frac{3-\a}{2}})$ in $L^{2}$. We could modify $w_{\e}^{i} \phi \vr_{\e}$ to $w_{\e}^{i} \phi z_{\e} $ for some properly constructed  $z_{\e} \in W^{1,2}(\Omega)$ which is a small pertubation of $(\tilde p_{\e}^{{(2)}})^{\frac 1 \gamma}$ and thus is a small perturbation of $\vr_{\e}$. We introduce the following key lemma: 

\begin{lemma}\label{lem-molli-pressure} For each $0<\e\ll 1,$ there exists $Z_{\e} \in C^{\infty}(\R^{3})$ such that $Z_{\e}$ is constant on $B(x_{\e,k}, \de_{3} \e)$ for each $k$,  and there holds the following estimates:
\ba\label{est-Ze}
\|Z_{\e} \|_{W^{1,2}(\R^{3})} \leq C, \quad \| Z_{\e} - \tilde p^{(2)}_{\e} \|_{L^{2}(\Omega)} \leq C \e, \quad \| Z_{\e} - \tilde p_{\e} \|_{L^{2}(\Omega)} \leq C \e^{\frac{3-\a}{2}}.
\ea

\end{lemma}

\begin{proof}
Let $0<\e \ll 1$. For the regular part $\tilde p_{\e}^{(2)} \in W^{1,2}(\Omega)$ in the decomposition \eqref{est-tp5},  we may extend it to the whole space $\R^{3}$, still denoted by $\tilde p_{\e}^{(2)} $,  and obtain
$$
\| \tilde p_{\e}^{(2)} \|_{W^{1,2}(\R^{3})} \leq C \|\tilde  p_{\e}^{(2)} \|_{W^{1,2}(\Omega)}  \leq C.
$$
Let $S_\s$ be the standard  Friedrichs's mollification operator and define
$$
\tilde Z_{\e} = S_{\de_{3}\e}[\tilde p_{\e}^{(2)} ] .
$$ 
Then $\tilde Z_{\e}  \in C^{\infty}(\R^{3})$ and
\be\label{est-tZe}
 \|\tilde Z_{\e}\|_{W^{1,2}(\R^{3})}  \leq \|\tilde p^{(2)}_{\e}\|_{W^{1,2}(\R^{3})}  \leq C,  \quad \|\tilde  Z_{\e} - \tilde p^{(2)}_{\e} \|_{L^{2}(\R^{3})} \leq C \e. 
\ee
For each $k\in \Z^{3}$, let $Z_{k}$ be the average of $\tilde Z_{\e}$ on $\e Q_{k}$, and let $\chi_{k} \in C_{c}^{\infty}(B(x_{\e, k}, \de_{4} \e))$ satisfying 
$$
\chi_{k}  = 1 \quad \mbox{on}  \ B(x_{\e, k}, \de_{3} \e)), \quad  0 \leq \chi_{k} \leq 1, \quad |\nabla \chi_{k}| \leq C \e^{-1}.
$$
Now we define
$$
Z_{\e} = \tilde Z_{\e} + \sum_{k\in \Z^{3}} \chi_{k} (Z_{k} - \tilde Z_{\e}). 
$$
Then $Z_{\e} = Z_{k}$ in $ B(x_{\e, k}, \de_{3} \e))$ for each $k\in \Z^{3}$. Moreover, by the Poincare--Wirtinger inequality on each cell $\e Q_{k}$ and the fact that $\supp \chi_{k} \cap \supp \chi_{k'} = \emptyset$ for any $k\neq k'$,   we have 
\ba\label{est-Zk-Ze-1}
\|\sum_{k\in \Z^{3}} \chi_{k} (Z_{k} - \tilde Z_{\e})\|_{L^{2}(\R^{d})}^{2} &  =  \sum_{k\in \Z^{3}} \| \chi_{k} (Z_{k} - \tilde Z_{\e})\|_{L^{2}(\R^{d})}^{2}\leq \sum_{k\in \Z^{3}} \e^{2}\| \nabla (Z_{k} - \tilde Z_{\e})\|_{L^{2}(\e Q_{k})}^{2}  \\
& = \e^{2} \| \nabla \tilde Z_{\e}\|_{L^{2}(\R^{3})}^{2}  \leq C \e^{2},
\ea 
and
\ba\label{est-Zk-Ze-2}
\| \nabla \sum_{k\in \Z^{3}} \chi_{k} (Z_{k} - \tilde Z_{\e})\|_{L^{2}(\R^{d})}^{2} &  \leq   \sum_{k\in \Z^{3}} \big(\| \chi_{k} \nabla (Z_{k} - \tilde Z_{\e})\|_{L^{2}(\R^{d})}^{2} + \| (\nabla \chi_{k} )(Z_{k} - \tilde Z_{\e})\|_{L^{2}(\R^{d})}^{2} \big)\\
& \leq C \sum_{k\in \Z^{3}}  \| \nabla (Z_{k} - \tilde Z_{\e})\|_{L^{2}(\e Q_{k})}^{2}     \leq C.
\ea
The first and second estimates in \eqref{est-Ze} follows immediately from \eqref{est-tZe}, \eqref{est-Zk-Ze-1} and \eqref{est-Zk-Ze-2}, while the last one following additionally from \eqref{est-tp5} and the fact $\e \leq \e^{\frac{3-\a}{2}}$. 
\end{proof}

Now we are ready to define the proper mollification of density $\vr_{\e}$. For a fixed $0<\de<1$ independent of $\e$, let
 \begin{equation}\label{multipliers}
 F_\delta(t)=(t_+ + \delta)^{1/\gamma}  \ \mbox{for any $t\in \R$}, \quad  z_{\e, \de} : = F_\delta(Z_\e); \quad
 b_\delta(r): = (r^\gamma+\delta)^{1/\gamma} \ \mbox{for any $r \geq 0$}.
\end{equation}
We shall use $z_{\e, \de}$ as a proper smooth approximation of $\vr_{\e}$ and test the momentum equations by $w_{\e}^{i} \phi z_{\e, \de} $ to derive the limit model. Before doing so, we summarize some useful estimates in the following lemma: 

\begin{lemma}\label{est-zde-rho} Fix $\de \in (0,1)$. Then
\ba\label{ze-est}
&\| z_{\e, \de} \|_{W^{1,2}(\Omega)} \leq C \de^{\frac{1}{\gamma}-1}, \quad  \|z_{\e, \de} \|_{L^{6\gamma}(\Omega)} \leq  C,\quad
 \nabla z_{\e, \de} = 0 \ \mbox{on} \bigcup_{k \in \Z^{3}} B(x_{\e, k}, \de_{3} \e),\\
 & \| z_{\e, \de}  -  b_\delta(\vr_{\e}) \|_{L^{2\gamma}(\Omega)}\leq C \e^{\frac{3- \a}{2\gamma}}, \quad z_{\e, \de}  \to  b_\delta(\vr) \mbox{ strongly in } L^{2\gamma}(\Omega) \ \mbox{as $\e \to 0$}. 
\ea

\end{lemma}

\begin{proof}
It is straightforward to deduce
\ba
&\| z_{\e, \de}\|_{L^{6\gamma}(\Omega)}  = \| Z_{\e,+} + \de \|_{L^{6}(\Omega)}^{\frac 1 \gamma} \leq C \| Z_{\e,+} + \de \|_{W^{1, 2}(\Omega)}^{\frac 1 \gamma}  \leq C,\\
&\| \nabla z_{\e, \de}\|_{L^{2 }(\Omega)}  =\frac{1}{\gamma} \| (Z_{\e,+} + \de)^{\frac{1}{\gamma}-1} \nabla Z_{\e,+}\|_{L^{2}(\Omega)}  \leq C \de^{\frac{1}{\gamma}-1} \| \nabla Z_{\e}\|_{L^{2}(\Omega)} \leq C \de^{\frac{1}{\gamma}-1}. 
\nn\ea
This gives the first two estimates in \eqref{ze-est}.  Since $Z_{\e}$ is constant on each $B(x_{\e, k}, \de_{3} \e)$, so is $z_{\e, \de} = F_\delta(Z_\e).$ Therefore $\nabla z_{\e, \de} = 0 \ \mbox{on} \bigcup_{k \in \Z^{3}} B(x_{\e, k}, \de_{3} \e)$. 

\medskip

Using the inequality $a^{s} - b^{s} \leq (a-b)^{s}$ for any $a, b\geq 0, 0<s<1$ together with the estimates in \eqref{est-Ze} and the strong convergence of density in \eqref{conv-r-f}, we have
\ba
&\| z_{\e, \de} - b_\delta(\vr_{\e})\|_{L^{2\gamma}(\Omega)}  \leq \| (Z_{\e} - \tilde p_{\e})^{\frac{1}{\gamma}}\|_{L^{2\gamma}(\Omega)}  =\| (Z_{\e} - \tilde p_{\e})\|_{L^{2}(\Omega)}^{\frac{1}{\gamma}} \leq C \e^{\frac{3 - \a}{2\gamma}} ,\\
&\|  b_\delta(\vr_{\e})-  b_\delta(\vr) \|_{L^{2\gamma}(\Omega)}  \leq \| (\vr_{\e}^{\g} - \vr^{\g})\|_{L^{2}(\Omega)}^{\frac{1}{\gamma}} \to 0.  
\nn\ea
Our desired results following immediately. 

\end{proof}

\section{Choice of test functions and limit passage}

Let $\phi \in C_{c}^{\infty}(\Omega_{\e})$. Since $w^i_{\e}$ vanishes on the holes in $\O_\e$,  the function $\phi w^i_{\e} z_{\e, \de}$ is a well-defined test function in the weak formulation \eqref{wk-eq2}. We thus obtain
\ba\label{test-phi-w-vr}
\int_\O \vr_\e \vu_\e \otimes \vu_\e : \nabla ( \phi w^i_{\e} z_{\e,\de} ) + p(\vr_\e) \dive ( \phi w^i_{\e} z_{\e,\de} ) \,\dx  = \int_\O \SSS (\nabla \vu_\e) : \nabla ( \phi w^i_{\e} z_{\e,\de} )   - \vr_\e \vf \cdot ( \phi w^i_{\e} z_{\e,\s} ) \,\dx.
\ea
We now analyze the above equality term by term. 

\subsection{The convective  term}

The first term on the left hand side of \eqref{test-phi-w-vr} can be written as
\ba\label{test-phi-w-vr-10}
I_1&:=\int_\O \vr_\e \vu_\e \otimes \vu_\e : \nabla ( \phi w^i_{\e} z_{\e,\de} ) \,\dx  =  \int_\O \vr_\e \vu_\e \otimes \vu_\e : (\nabla  \phi)\otimes w^i_{\e} z_{\e,\de}  \,\dx  \\
&\quad + \int_\O \vr_\e \vu_\e \otimes \vu_\e : \phi \nabla w^i_{ \e} z_{\e,\de}  \,\dx + \int_\O \vr_\e \vu_\e \otimes \vu_\e : \phi w^i_{\e}\otimes \nabla z_{\e,\de} \,\dx.
\ea
By the estimates for $(\vr_\e, \vu_\e)$ in \eqref{est-r-2} and \eqref{est-u-3}, the estimates for $w^i_{\e}$ in Proposition \ref{lem-local-1},  and the estimates for $z_{\e,\de}$ in Lemma \ref{lem-molli-pressure}, we have
\ba\label{test-phi-w-vr-11}
 \int_\O \vr_\e \vu_\e \otimes \vu_\e : (\nabla  \phi)\otimes w^i_{\e} z_{\e,\de}  \,\dx &\leq \|\vr_\e\|_{L^{2\g}(\O)} \|\vu_\e\|_{L^6(\O)}^2 \|\nabla  \phi\|_{L^\infty(\O)}  \|w^i_{\e}\|_{L^\infty(\O)}  \|z_{\e,\de}\|_{L^{6\g}(\O)}\\
 &\leq C \e^{3-\a}, 
 \ea
\ba\label{test-phi-w-vr-12}
\int_\O \vr_\e \vu_\e \otimes \vu_\e : \phi \nabla w^i_{\e} z_{\e,\de}  \,\dx &\leq \|\vr_\e\|_{L^{2\g}(\O)} \|\vu_\e\|_{L^6(\O)}^2 \|\phi\|_{L^\infty(\O)}  \|\nabla w^i_{\e}\|_{L^{\frac{3\g}{2(\g-1)}}(\O)}  \|z_{\e,\de}\|_{L^{6\gamma}(\O)}\\
 &\leq C \e^{3-\a} \|\nabla w^i_{\e}\|_{L^{\frac{9}{4}}(\O)}  \leq C \e^{3-2\a} \e^{\frac{4}{3}(\a -1)},
\ea
and
\ba\label{test-phi-w-vr-13}
\int_\O \vr_\e \vu_\e \otimes \vu_\e : \phi w^i_{\e}\otimes \nabla z_{\e,\de} \,\dx & \leq \|\vr_\e\|_{L^{2\g}(\O)} \|\vu_\e\|_{L^6(\O)}^2 \|\phi\|_{L^\infty(\O)}  \|w^i_{\e}\|_{L^\infty(\O)}  \|\nabla z_{\e,\de}\|_{L^{2}(\O)}\\
 &\leq C \e^{3-\a} \de^{\frac{1}{\g} - 1}.
\ea
We thus have $I_1 \to 0 $ as $\e \to 0$ for any fixed $\de\in (0,1)$. 

\subsection{The pressure term}

For the second term on the left hand side of \eqref{test-phi-w-vr}, by \eqref{def-tp0} and the fact $w^i_{\e}$ is divergence free, we have
\ba\label{test-phi-w-vr-20}
I_{2}&:=\int_\O  p(\vr_\e) \dive ( \phi w^i_{\e} z_{\e,\de} ) \,\dx = \int_\O  \tilde p_\e \dive ( \phi w^i_{\e} z_{\e,\de} ) \,\dx  = \int_\O  \tilde p_\e ( \nabla \phi \cdot  w^i_{\e} z_{\e,\de} +  \phi  w^i_{\e}  \cdot \nabla z_{\e,\de}) \,\dx\\
& = \int_\O  Z_{\e} ( \nabla \phi \cdot  w^i_{\e} z_{\e,\de} +  \phi  w^i_{\e}  \cdot \nabla z_{\e,\de}) \,\dx + \int_\O  (\tilde p_\e - Z_{\e}) ( \nabla \phi \cdot  w^i_{\e} z_{\e,\de} +  \phi  w^i_{\e}  \cdot \nabla z_{\e,\de}) \,\dx = : I_{2,1} + I_{2,2}.
\ea

For the second term on the right-hand side of \eqref{test-phi-w-vr-20}, by \eqref{est-Ze} and \eqref{ze-est}, we have
\ba\label{test-phi-w-vr-22}
 I_{2,2} \leq C \|\tilde p_\e - Z_{\e}\|_{L^2(\O)} \left(  \|z_{\e,\de}\|_{L^{2\g}(\O)} \|w^i_{\e}\|_{L^\infty(\O)}  +   \| \nabla z_{\e,\de}\|_{L^{2}(\O)} \|w^i_{\e}\|_{L^\infty(\O)}  \right) \leq  C \e^{\frac{3-\a}{2}}  \de^{\frac{1}{\gamma} - 1}. 
\ea

It is more tricky to handle the first term on the right hand side of \eqref{test-phi-w-vr-20}.  We introduce the primitive function 
$$
 G_\delta(t): =\int_0^t F_\delta(\tau)\, {\rm d} \tau,\quad H_\delta(t): = t F_\delta(t)-G_\delta(t).
$$
Then $\nabla H_\delta(Z_\varepsilon)=Z_\varepsilon\nabla z_{\e, \de}$. Therefore, 
\ba\label{test-phi-w-vr-21}
I_{2,1} &= \int_\O   Z_{\e} ( \nabla \phi \cdot  w^i_{\e} z_{\e, \de}  +  \phi  w^i_{\e}  \cdot \nabla z_{\e, \de} ) \,\dx  \\
&= \int_\O  ( Z_{\e} F_{\de}(Z_{\e}) \nabla \phi \cdot  w^i_{\e}  + \phi  w^i_{\e}  \cdot \nabla H_{\de}(Z_{\e})\,\dx \\
&  =   \int_\O  ( Z_{\e} F_{\de}(Z_{\e}) \nabla \phi \cdot  w^i_{\e}   -  H_{\de}(Z_{\e}) \nabla \phi \cdot  w^i_{\e}   \,\dx  \\
& =  \int_\O   G_{\de}(Z_{\e}) \nabla \phi \cdot  w^i_{\e}     \,\dx.
\ea
Since $G_\de(t)$ grows at most as $|t F_{\de} (t) |\leq C_{\de} (|t| + \de)^{1+ \frac{1}{\g}}$, the strong convergence $Z_{\e} \to \tilde p = \vr^{\gamma}$ in $L^{2}(\Omega)$ implies
$$
G_\de(Z_{\e}) \to G_\de(\vr^{\gamma}) \ \mbox{in} \ L^{\frac{2\g}{\g+1}}(\Omega). 
$$
Together with the fact $w^{i}_{\e} \to e^{i}$ in $L^{q}(\Omega)$ for any $q\in [1, \infty))$ (see \eqref{estW-I}), we thus have
\ba\label{limt-I2}
I_{2} \to \int_\O   G_{\de}(\vr^{\gamma}) \nabla \phi \cdot  e^i     \,\dx , \quad \mbox{as $\e \to 0$, for any fixed $\de\in (0,1)$}.
\ea

\subsection{The stress tensor term}

We now deal with the first term on the right hand side related to the stress tensor:
\ba\label{test-phi-w-vr-3}
I_{3} & : =  \int_\O \SSS(\nabla \vu_\e) : \nabla ( \phi w^i_{\e} z_{\e,\de} )\,\dx  \\
& = \int_\O \mu \nabla \vu_\e : \nabla ( \phi w^i_{\e} z_{\e,\de} )\,\dx  + \int_\O (\l + \frac{\mu}{3}) \dive \vu_\e \dive( \phi w^i_{\e} z_{\e,\de} )\,\dx =: I_{3,1} + I_{3,2}.
\ea
Similarly as before we will frequently use the estimates for $z_{\e, \de}$ in Lemma \ref{est-zde-rho}  and the estimates for $w_\e^{i}$ in Proposition \ref{lem-local-1}.

Using $\dive w_{\e}^{i} = 0$ gives
\ba\label{test-phi-w-vr-30}
I_{3,2} &  = \int_\O (\l + \frac{\mu}{3}) \dive \vu_\e (w^i_{\e} z_{\e,\de} \cdot \nabla \phi    +  \phi  w^i_{\e} \cdot \nabla z_{\e,\de} )\,\dx \\
& \leq \|\dive \vu_\e\|_{L^{2}(\Omega)} \left(  \|z_{\e,\de}\|_{L^{2\g}(\O)} \|w^i_{\e}\|_{L^\infty(\O)}  +   \| \nabla z_{\e,\de}\|_{L^{2}(\O)} \|w^i_{\e}\|_{L^\infty(\O)}  \right) \leq  C \e^{\frac{3-\a}{2}}  \de^{\frac{1}{\gamma} - 1} \to 0, 
\ea
 as $\e \to 0$, for any fixed $\de\in (0,1)$.

It is crucial to handle $I_{3,1}$. We compute 
\ba\label{test-phi-w-vr-31}
I_{3,1} & : = \int_\O \mu \nabla \vu_\e :  \left( \phi  z_{\e,\de} \nabla w^i_{\e} + \nabla (\phi z_{\e,\de}) \otimes w^i_{\e}  \right) \,\dx \\
& \quad =  \int_\O \mu \nabla ( \phi z_{\e,\de} \vu_\e) :  \nabla w^i_{\e}  \,\dx  -  \int_\O \mu  \nabla (\phi z_{\e,\de} ) \otimes \vu_\e :  \nabla w^i_{\e}  \,\dx + \int_\O \mu \nabla \vu_\e :  ( \nabla (\phi z_{\e,\de}) \otimes w^i_{\e}) \,\dx.
\ea
Using the  estimate of $z_{\e,\de}$ in Lemma \ref{est-zde-rho}  the estimate of $w_{\e}^{i}$ in Proposition \ref{lem-local-1} gives 
\ba\label{test-phi-w-vr-32-1}
&  \int_\O \mu \nabla \vu_\e :  ( \nabla (\phi z_{\e,\de}) \otimes w^i_{\e}) \,\dx  \leq C   \|\nabla \vu_\e \|_{L^2(\O)} \|w^i_{\e}\|_{L^\infty(\O)} \|  \phi\|_{W^{1,\infty}(\O)} \| z_{\e,\de}\|_{W^{1,2}(\O)}  \\
& \quad \leq C  \e^{\frac{3-\a}{2}}    \de^{\frac{1}{\gamma} - 1}   \to 0,  \quad \mbox{as $\e \to 0$, for any fixed $\de\in (0,1)$}.
\ea
Further by  the fact that $z_{\e,\de}$ is constant on each $\e Q_{k} \setminus B(x_{\e,k}, \de_{3} \e)$ and the pointwise estimate in Proposition \ref{lem-local-1}, we have
\ba\label{test-phi-w-vr-32-2}
& -  \int_\O \mu  \nabla (\phi z_{\e,\de} ) \otimes \vu_\e :  \nabla w^i_{\e}  \,\dx  \\
& \quad \leq C  \| \vu_\e \|_{L^2(\O)}  \big( \|\nabla w^i_{\e}\|_{L^\infty( \cup_{k\in K_{\e}} (\e Q_{k} \setminus B(x_{\e,k}, \de_{3} \e)))}  \| \nabla z_{\e,\de}\|_{L^{2}(\O)}  +  \| \nabla w^i_{\e}\|_{L^{\frac{2\g}{\g-1}}(\O)}  \|z_{\e,\de}\|_{L^{2\gamma}(\O)} \big) \\
& \quad \leq C  (\e^{3 - \a}  \e^{\a - 2}  \de^{\frac{1}{\gamma} - 1} + \e^{3 - 2\a}  \e^{\frac{3(\g-1)(\a-1)}{2\g}}  )  \to 0,  \quad \mbox{as $\e \to 0$, for any fixed $\de\in (0,1)$}.
\ea

By \eqref{We-Qe-eq},  we have that
 \ba\label{test-phi-w-vr-33}
& \int_\O \mu \nabla ( \phi z_{\e,\de} \vu_\e) :  \nabla w^i_{\e}  \,\dx  =  \mu \langle -\Delta w_\e^{i} ,  \phi z_{\e,\de} \vu_\e \rangle_{\O_{\e}} \\
&=   \mu \langle (-\Delta w_\e^{i} + \nabla q_\e^{i} - \e^{\a - 3} M_{0}^{i},  \phi z_{\e,\de} \vu_\e \rangle_{\O_{\e}}   - \mu \langle \nabla q_\e^{i},  \phi z_{\e,\de} \vu_\e \rangle_{\O_{\e}}  + \mu \e^{\a - 3} \langle   M_{0}^{i},  \phi z_{\e,\de} \vu_\e \rangle_{\O_{\e}} ,
\ea
where
 \ba\label{test-phi-w-vr-34}
& \mu \langle (-\Delta w_\e^{i} + \nabla q_\e^{i} - \e^{\a - 3} M_{0}^{i},  \phi z_{\e,\de} \vu_\e \rangle_{\O_{\e}}  \leq C \e  \e^{\a - 3} \|\phi z_{\e,\de} \vu_\e\|_{W^{1,2}_{0}(\Omega_{\e})} \leq C \de^{\frac{1}{\gamma} - 1} \e^{\frac{\a - 1}{2}} \to 0,
\ea
 as $\e \to 0$, for any fixed $\de\in (0,1)$; while, by the strong convergence $ z_{\e, \de}  \to  b_\delta(\vr) \mbox{ strongly in } L^{2\gamma}(\Omega)$ in \eqref{ze-est} and the weak convergence $\e^{\a- 3} \vu_{\e} \to \vu$ weakly in $L^{2}(\Omega)$, we have
\ba\label{test-phi-w-vr-35}
 \mu \e^{\a - 3} \langle   M_{0}^{i},  \phi z_{\e,\de} \vu_\e \rangle_{\O_{\e}} \to \mu \int_{\Omega}  M_{0}^{i} \phi b_\delta(\vr)  \vu\, \dx.
 \ea
 Now it is left to handle the term $- \mu \langle \nabla q_\e^{i},  \phi z_{\e,\de} \vu_\e \rangle_{\O_{\e}}$.  Using the renormalized continuity  equation  gives
 \ba\label{test-phi-w-vr-36}
 & - \mu \langle \nabla q_\e^{i},  \phi z_{\e,\de} \vu_\e \rangle_{\O_{\e}} \\
 &=  - \mu \langle \nabla (q_\e^{i} \phi),  z_{\e,\de} \vu_\e \rangle_{\O_{\e}} + \mu \langle q_\e^{i}, \nabla \phi \cdot  z_{\e,\de} \vu_\e \rangle_{\O_{\e}} \\
 & = - \mu \langle \nabla (q_\e^{i} \phi),  b_{\de} (\vr_{\e}) \vu_\e \rangle_{\O_{\e}} - \mu \langle \nabla (q_\e^{i} \phi),  (z_{\e, \de} - b_{\de} (\vr_{\e}) )\vu_\e \rangle_{\O_{\e}} + \mu \langle q_\e^{i}, \nabla \phi \cdot  z_{\e,\de} \vu_\e \rangle_{\O_{\e}}\\
&=  \mu \langle  q_\e^{i} \phi,  ( b_{\de}( \vr_{\e}) - b_{\de}'(\vr_{\e}) \vr_{\e} ) \dive \vu_{\e} \rangle_{\O_{\e}} - \mu \langle \nabla (q_\e^{i} \phi),  (z_{\e, \de} - b_{\de} (\vr_{\e}) )\vu_\e \rangle_{\O_{\e}} + \mu \langle q_\e^{i}, \nabla \phi \cdot  z_{\e,\de} \vu_\e \rangle_{\O_{\e}} \\
&=  \mu \langle  q_\e^{i} \phi,  ( b_{\de}( \vr_{\e}) - b_{\de}'(\vr_{\e}) \vr_{\e} ) \dive \vu_{\e} \rangle_{\O_{\e}} + \mu \langle q_\e^{i} , \nabla\phi \cdot   b_{\de} (\vr_{\e}) \vu_\e \rangle_{\O_{\e}}  - \mu \langle \nabla q_\e^{i} , \phi  (z_{\e, \de} - b_{\de} (\vr_{\e}) )\vu_\e \rangle_{\O_{\e}}.
 \ea
The first term on the right hand side of \eqref{test-phi-w-vr-36} is uniformly small as $\de \to 0$: 
 \ba\label{test-phi-w-vr-37}
   &\langle  q_\e^{i} \phi,  ( b_{\de}( \vr_{\e}) - b_{\de}'(\vr_{\e}) \vr_{\e} ) \dive \vu_{\e} \rangle_{\O_{\e}}    =    \langle  q_\e^{i} \phi,  \de (\vr_{\e}^{\gamma} + \de)^{\frac{1}{\g}-1}  \dive \vu_{\e} \rangle_{\O_{\e}} \\
   &\leq \de^{\frac 1 \gamma}    \|q_\e^{i}\|_{L^{2}(\Omega)} \| \phi\|_{L^{\infty}(\Omega)}  \|\dive\vu_{\e}\|_{L^{2}(\Omega)}   \leq C \de^{\frac 1 \gamma}  \e^{\frac{\a - 3}{2}} \e^{\frac{3-\a}{2}} \leq C \de^{\frac 1 \gamma} .
 \ea
 The second term on the right hand side of \eqref{test-phi-w-vr-36} is uniformly small as $\e\to 0$:
 \ba\label{test-phi-w-vr-38}
 &\langle q_\e^{i} , \nabla\phi \cdot   b_{\de} (\vr_{\e})  \vu_\e \rangle_{\O_{\e}} \leq  \|q_\e^{i}\|_{L^{2}(\Omega)} \| \nabla \phi\|_{L^{\infty}(\Omega)} \| b_{\de} (\vr_{\e}) \|_{L^{2\g}(\Omega)}  \|\vu_{\e}\|_{L^{3}(\Omega)} \\
 &\leq C \e^{\frac{\a-3}{2}}   \e^{\frac{3(3-\a)}{4}} \leq C \e^{\frac{3-\a}{4}}
 \ea
 The third term is the trickiest. Direct computation gives no smallness: 
 \ba\label{test-phi-w-vr-39}
 &\langle \nabla q_\e^{i} , \phi  (z_{\e, \de} - b_{\de} (\vr_{\e}) )\vu_\e \rangle_{\O_{\e}} \leq  \| \nabla q_\e^{i}\|_{L^{2}(\Omega)} \|  \phi\|_{L^{\infty}(\Omega)} \| z_{\e, \de} - b_{\de} (\vr_{\e} \|_{L^{2\g}(\Omega)}  \|\vu_{\e}\|_{L^{\frac{2\g}{\g-1}}(\Omega)}  \\
 &\leq C \e^{ -2\a + \frac{3(\a-1)}{2}} \e^{\frac{3-\a}{ 2\g}} \e^{(1-\frac{3}{4\g})(3-\a)} = C \e^{-\frac{3( \a - 1)}{2} - \frac{3-\a}{4\g} },
 \ea
where the power $-\frac{3( \a - 1)}{2} - \frac{3-\a}{4\g}$ is always negative for any $\g\geq 1, \  \a\geq 1$. The following lemma is crucial to handle this term:
\begin{lemma}\label{lem-qru}
Let $\gamma\geq 3$. Then for each $u\in W^{1,2}_0(\Omega_\varepsilon;\R^3)$,
\be\label{qu-est}
\| u \cdot\nabla q_\e ^i\|_{L^{(2\g)'}(\Omega)}  \leq C \e^{(\frac{1}{2}-\frac{3}{2\gamma}) \a }\varepsilon^{-\frac{3}{2} + \frac{3}{2\gamma}} \|\nabla u\|_{L^{2}(\Omega)}.
\ee

\end{lemma}
The proof of this lemma is postponed  to Appendix.  With Lemma \ref{lem-qru} at hand, we thus have 
\be\label{qu-est-310}
\| \vu_{\e}\cdot\nabla q_\varepsilon^i\|_{L^{(2\g)'}(\Omega)}  \leq C \e^{(\frac{1}{2}-\frac{3}{2\gamma}) \a }\varepsilon^{-\frac{3}{2} + \frac{3}{2\gamma}} \e^{\frac{3-\a}{2}} \leq C \e^{-\frac{3(\a - 1)}{2\gamma}}.
\ee
Therefore 
  \ba\label{test-phi-w-vr-311}
 &\langle \nabla q_\e^{i} , \phi  (z_{\e, \de} - b_{\de} (\vr_{\e}) )\vu_\e \rangle_{\O_{\e}} \leq   \|  \phi\|_{L^{\infty}(\Omega)} \| z_{\e, \de} - b_{\de} (\vr_{\e} \|_{L^{2\g}(\Omega)}  \| \vu_{\e}\cdot\nabla q_\varepsilon^i\|_{L^{(2\g)'}(\Omega)}  \\
 &\leq C  \e^{\frac{3-\a}{ 2\g}} \e^{-\frac{3(\a - 1)}{2\gamma}} = C \e^{\frac{3-2\a}{ \g}} \to 0 \ \mbox{as $\e \to 0$}. \ea
This is the only term that we need the constrain $  \a<\frac{3}{2}$.

\subsection{End of the proof}
For the last term in \eqref{test-phi-w-vr} related to the external force, it is direct to show
\ba\label{end-1}
\int_\O   \vr_\e \vf \cdot ( \phi w^i_{\e} z_{\e,\s} ) \,\dx \to \int_\O   \vr  \vf \cdot ( \phi e^{i} b_{\de}(\vr) ) \,\dx .
\ea
Summarizing the above estimates and passing $\e \to 0$ in \eqref{test-phi-w-vr} implies
\ba\label{end-2}
 \int_\O   G_{\de}(\vr^{\gamma}) \nabla \phi \cdot  e^i     \,\dx = \mu \int_{\Omega}  M_{0}^{i} \phi b_\delta(\vr)  \vu\, \dx  - \int_\O   \vr  \vf \cdot ( \phi e^{i} b_{\de}(\vr) ) \,\dx + O(\de^{\frac{1}{\gamma}}).
\ea
By the fact $ \vr\in L^{2\g} (\Omega)$ and the inequality  $0\le b_\delta(t)-t \leq \delta^{\frac{1}{\gamma}}$ for any $t\geq 0$,  we have
$$
 b_\delta(\vr) \to \vr \quad \mbox{strongly in}  \ L^{2\g}(\Omega). 
$$
Similarly, we have 
$$
 G_\delta(\vr^{\g}) = \int_0^{\vr^{\g}}(t+\delta)^{\frac{1}{\gamma}} \,{\rm d}  t = \frac{\gamma}{\gamma+1} ((\vr^{\g}+\delta)^{1+\frac{1}{\gamma}} - \delta^{1+\frac{1}{\gamma}})
 \to\frac{\gamma}{\gamma+1} \vr^{\g+1}\quad \mbox{strongly in } L^\frac{2\g}{\g+1}(\Omega).
$$

Hence, passing $\de \to 0$ in \eqref{end-2} implies
\ba\label{end-3}
 \frac{\g}{\g+1} \int_\O   \vr^{\gamma+1} \nabla \phi \cdot  e^i     \,\dx = \mu \int_{\Omega}  M_{0}^{i} \phi \vr   \vu\, \dx  - \int_\O   \vr  \vf \cdot ( \phi e^{i} \vr) \,\dx,
\ea
which gives, in the sense of distribution,
\ba\label{end-4}
 \mu   M_{0}  \vr \vu =  \vr^2 \vf - \frac{\g}{\g+1} \nabla  \vr^{\g+1}.
\ea
Recall the fact $\vr^\g \in W^{1,2}(\O)$. Then we finally obtain the Darcy's law:
\ba\label{end}
 \mu   M_{0} \vu =   \vr \vf - \nabla  \vr^{\g}  \ \mbox{in $\{\vr>0\}$}.
\ea
It follows form $\dive(\vr_{\e} \vu_{\e})$ that $\dive(\vr \vu) = 0$.

\appendix

\section{Proof of Lemma \ref{lem-qru}}
 
Let $p^{*} = (2\g)' = \frac{2\g}{2\g-1}$. We may extend $u$ by zero in the holes and outside $\Omega$. Since $u$ vanishes on
the holes $T_{\e, k} \supset B(x_{\e, k}, \de_{1} \e^{\a})$, there holds the following  Poincar\'e  inequality for  $ \de_{1} \e^{\a} \leq r \leq 2 \e$:
\ba\label{localP}
 \|u\|_{L^2(B(x_{\e, k}, r))}^{2}   &= \int_{B(x_{\e, k}, r)\setminus B(x_{\e, k}, \de_{1} \e^{\a})} |u(x)|^2 \,\dx = \int_{\de_1\e^{\a}}^{r} \int_{\mathbb{S}^2} |u(t \o)|^2 t^2 \,{\rm d} \o \,{\rm d} t \\
&= \int_{\de_1\e^{\a}}^{r} \int_{\mathbb{S}^2} \left|\int_{\de_1\e^{\a}}^{t} (\nabla u) (s \o) \cdot \o \, {\rm d}s\right|^2   t^2 \,{\rm d} \o \,{\rm d} t \\
& \leq \int_{\mathbb{S}^2} \int_{\de_1\e^{\a}}^{r} t^2 \left(\int_{\de_1\e^{\a}}^{t} s^{-2}\,{\rm d}s\right) \int_{\de_1\e^{\a}}^{t} s^2 |\nabla u(s \o)|^2 \, {\rm d} s  \,{\rm d} t \,{\rm d} \o \\
&\leq    C(r^3\e^{-\a})   \|\nabla u\|_{L^2(B(x_{\e, k}, r))}^{2} ,
\ea

By the scaled Sobolev inequality on a ball, we have
\ba\label{localS}
   \|u\|_{L^6 (B(x_{\e, k},r))} & \leq C ( \|\nabla u\|_{L^2(B(x_{\e, k}, r))} + r^{-1}  \|  u\|_{L^2(B(x_{\e, k}, r))} ) \\
   & \leq  C  ( \|\nabla u\|_{L^2(B(x_{\e, k}, r))} + r^{-1}  (r^3\e^{-\a})^{\frac 12} \| \nabla  u\|_{L^2(B(x_{\e, k}, r))} )\\
   & \leq  C(r\e^{-\a})^{\frac 1 2}   \|\nabla u\|_{L^2(B(x_{\e, k}, r))}, \quad  \de_{1} \e^{\a} \leq r \leq 2 \e.
\ea
Let 
$$
r_{j} = 2^{j} \de_{1} \e^{\a}, \quad A_{k,j}: = \{x \in  \e Q_{k}: r_{j}\leq  |x-x_{\e, k}| < r_{j+1}\}, \ j \in Z_{+}.
$$
On each annulus $A_{k,j}$, by \eqref{localS}, we have
\begin{align*}
 \| u  \|_{L^{p_*}(A_{k,j})} & \leq C \| u \|_{L^{6}(A_{k,j})} | A_{k,j} |^{\frac{1}{p^{*}} - \frac 16} \\
 & \leq C (r_{j} \e^{-\a})^{\frac 12}  r_{j}^{\frac{3}{p^{*}} - \frac 12} \|\nabla u\|_{L^2(B(x_{\e, k}, 2r_{j}))}  \leq C \e^{ - \frac \a 2} r_{j}^{\frac{3}{p^{*}}} \|\nabla u\|_{L^2(B(x_{\e, k}, 2r_{j}))}  .
\end{align*}
Then, the pointwise estimate of $q_{\e}^{i}$ in Proposition \ref{lem-local-1}, we have 
\begin{align*}
 \|{u\cdot\nabla q_{\e}^{i}}\|_{L^{p_*}(A_{k,j})}
  &\leq C  \e^{ - \frac \a 2} r_{j}^{\frac{3}{p^{*}}}  \e^{\a} r_{j}^{-3}  \|\nabla u\|_{L^2(B(x_{\e, k}, 2r_{j}))} \leq  C \e^{\frac{\a}{2}} r_j^{\frac{-3}{2\gamma}}\|\nabla u\|_{L^2(B(x_{\e, k}, 2\e)} .
\end{align*}
We can thus take the sum over $j$ and obtain 
\begin{align*}
 \| u\cdot\nabla q_{\e}^{i} \|_{L^{p_*}( \e Q_{k} )} \leq  C \e^{\frac{\a}{2}} \e^{\frac{-3\a}{2\gamma}}\|\nabla u\|_{L^2(B(x_{\e, k}, 2\e)} .
\end{align*}
Thus, 
\begin{align*}
 \| u\cdot\nabla q_{\e}^{i}\|_{L^{p_*}(  \Omega_{\e})}^{p^{*}}  =   \sum_{k \in \tilde K_{\e}} \| u\cdot\nabla q_{\e}^{i} \|_{L^{p_*}( \e Q_{k}  \cap \Omega_{\e})}^{p^{*}} \leq  C  \sum_{k\in \tilde K_{\e}}  (\e^{(\frac{\a}{2} - \frac{3\a}{2\gamma}) p^{*}}\|\nabla u\|_{L^2(B(x_{\e, k}, 2\e))}^{p^{*}} , 
\end{align*}
where $\tilde K_{\e} : = \{k\in \Z^{3}:  \e Q_{k} \cap \Omega \neq \emptyset\}$ satisfying $\# \tilde K_{\e} = O(\e^{-3})$.  Since $p^* <2$,  H\"older inequality gives 
$$
 \big( \sum_{k\in \tilde K_{\e}}   \|\nabla u\|_{L^2(B(x_{\e, k}, 2\e))}^{p^{*}} \big)^{\frac {1}{ p^{*}}}
 \leq  \e^{-3(\frac {1}{p^{*}} -\frac 12}) \big( \sum_{k\in \tilde K_{\e}}   \|\nabla u\|_{L^2(B(x_{\e, k}, 2\e))}^{2} \big)^{\frac {1}{ 2} }.
$$
Together with the fact that enlarged balls $B(x_{\e, k}, 4\e)$ have bounded overlap, we obtain
$$\sum_{k\in \tilde K_{\e}}   \|\nabla u\|_{L^2(B(x_{\e, k}, 2\e))}^{2}  \leq  C  \|\nabla u\|_{L^2(\Omega_{\e})}^{2}.$$
Consequently, 
\begin{align*}
 \| u\cdot\nabla q_{\e}^{i}\|_{L^{p_*}(  \Omega_{\e})}  \leq  C     \e^{(\frac{\a}{2} - \frac{3\a}{2\gamma})}    \e^{-3(\frac {1}{p^{*}} -\frac 12}) \|\nabla u\|_{L^2(\Omega_{\e})} =  C     \e^{(\frac{1}{2} - \frac{3}{2\gamma}) \a }    \e^{-3(\frac {1}{2} -\frac {1}{2\g}}) \|\nabla u\|_{L^2(\Omega_{\e})},
 \end{align*}
which is our desired result \eqref{qu-est}.

\section*{Acknowledgements}
The author is partially supported by Basic Research Program of Jiangsu (Grant No. BK20240058), by National Natural Science Foundation of China (Grant No. 12671257), and  by the Fundamental Research Funds for the Central Universities (Grant No. 2026300394). 

%
%


\end{document}